\documentclass[11pt]{amsart}
\usepackage[letterpaper,hmargin=1.03in,vmargin=0.91in]{geometry}
\usepackage{amssymb}
\usepackage[hidelinks]{hyperref}
\newtheorem{theorem}{Theorem}
\newtheorem{lemma}[theorem]{Lemma}
\newcommand{\Fix}{\operatorname{Fix}}
\newcommand{\dist}{\operatorname{dist}}
\newcommand{\diam}{\operatorname{diam}}
\newcommand{\Lip}{\operatorname{Lip}}
\newcommand{\bil}[2]{\langle #1,#2\rangle}
\newcommand{\norm}[1]{\lVert #1\rVert}

\title[The sharp fixed-point threshold]{The sharp fixed-point threshold for uniformly Lipschitzian maps on Hilbert and CAT(0) spaces}
\author{Ma Yicen}
\date{December 3, 2026}
\hypersetup{pdftitle={The sharp fixed-point threshold for uniformly Lipschitzian maps on Hilbert and CAT(0) spaces},pdfauthor={Ma Yicen}}

\begin{document}

\begin{abstract}
We resolve the Goebel--Kirk problem of determining the sharp fixed-point
threshold for uniformly Lipschitzian mappings in real Hilbert spaces.
Every self-map \(T\) of a nonempty bounded closed convex subset of such a
space has a fixed point if \(\sup_{n\ge1}\Lip(T^n)<\pi/2\).
Baillon's fixed-point-free example attains the threshold. The proof uses an angular
estimate to decrease the variance of invariant means. Its metric form
gives the same threshold for semigroup actions on bounded complete
CAT(0) spaces when the semigroup admits a left invariant mean on all
bounded functions. We construct a H\"older retraction onto the common
fixed-point set and bound the distance to that set by the root-mean-square
displacement of an orbit. We also prove fixed-point existence for
mean nonexpansive mappings with any positive first weight on bounded
closed convex subsets of uniformly convex Banach spaces or of complete
CAT(0) spaces. In the CAT(0) case the orbit barycenter defines a
nonexpansive retraction.
\end{abstract}

\maketitle

\section{Introduction}

Goebel and Kirk initiated the study of fixed points of maps whose iterates
have a uniform Lipschitz bound \cite{gk}. Their theorem gives the range
\(k<\sqrt{5}/2\) in Hilbert spaces \cite[Chapter~16]{gkbook}.
Lifschitz extended this to \(k<\sqrt{2}\) for self-maps of nonempty bounded
closed convex subsets of Hilbert spaces
\cite{lif,gkbook}. Baillon gave a fixed-point-free example with \(k=\pi/2\)
\cite[\S2]{baillon}. The example and the theorem of Lifschitz are also
presented as Example~16.1 and Theorem~16.2 of \cite{gkbook}.

G\'ornicki asked explicitly whether the theorem holds in the
intervening range \(\sqrt{2}\le k<\pi/2\)
\cite[\S8, Problem 1]{gornicki}. Llorens-Fuster discussed the question
in \cite[p.~100]{llorens}, and Esp\'inola, Jap\'on and Souza listed the
optimal Hilbert-space bound as unknown in \cite[p.~247]{ejs}.

\begin{theorem}\label{thm:main}
Let \(H\) be a real Hilbert space, let \(C\subset H\) be nonempty,
bounded, closed and convex, and let \(T:C\to C\). If
\[
  \sup_{n\ge 1}\Lip(T^n)<\frac{\pi}{2},
\]
then \(T\) has a fixed point in \(C\). For \(H=\ell_2\), the threshold is
sharp, and the conclusion can fail when the supremum equals \(\pi/2\).
\end{theorem}

For semigroup actions on Hilbert spaces, Downing and Ray proved common
fixed-point existence at \(k<\sqrt{2}\) under left reversibility
\cite[Theorem~1]{downingray}. Invariant means were used by Takahashi in
the nonexpansive setting \cite{takahashi}. Ishihara and Takahashi
developed the corresponding mean-based approach for uniformly
Lipschitzian semigroups \cite{ishihara}, and Wi\'snicki obtained a
H\"older continuous retraction onto the common fixed-point set under
the hypotheses of \cite[Theorem~2.2]{wisnicki}.

The new step is to interpolate between the barycenter of an invariant
mean and each point of \(C\), apply the iterates of \(T\), and average
in a prescribed order. The resulting curve has orthogonal endpoints.
Its angular separation gives the factor \(2/\pi\) in the variance estimate.

A metric version of the variance estimate uses nearest-point projection
and Alexandrov angles. It yields the CAT(0) fixed-point theorem and
orbit error bound in Theorem~\ref{thm:cat-fixed}. A stable choice of the
interpolation then gives the H\"older retraction of
Theorem~\ref{thm:holder}. For mean nonexpansive mappings we control
the variance through a recurrence for distances between iterates.
Theorem~\ref{thm:mean} answers the small-first-weight question
in uniformly convex Banach spaces and CAT(0) spaces.

\section{An estimate for a Hilbert-space curve}

\begin{lemma}\label{lem:angle}
Let \(\gamma:[0,1]\to K\) be \(L\)-Lipschitz, where \(K\) is a real
Hilbert space. Suppose that
\(\bil{\gamma(0)}{\gamma(1)}=0\). For every integer \(N\ge 1\),
\[
  \min_{0\le i\le N}\norm{\gamma(i/N)}
  \le \frac{L}{2N\sin(\pi/(4N))}.
\]
In particular, \(\min_{t\in[0,1]}\norm{\gamma(t)}\le 2L/\pi\).
\end{lemma}

\begin{proof}
Write \(y_i=\gamma(i/N)\) and \(a_N=\min_i\norm{y_i}\).
If \(a_N=0\), the claimed estimate holds. Otherwise set
\(u_i=y_i/\norm{y_i}\). Angular distance on the unit sphere is
\(\theta(u,v)=\arccos\bil{u}{v}\). It obeys the triangle inequality.
Indeed, for unit vectors \(u,v,w\), writing
\(\alpha=\theta(u,v)\) and \(\beta=\theta(v,w)\), the orthogonal
decomposition along \(v\) and Cauchy--Schwarz give
\(\bil{u}{w}\ge \cos\alpha\cos\beta-\sin\alpha\sin\beta\).
This gives \(\theta(u,w)\le \alpha+\beta\) when \(\alpha+\beta\le\pi\),
and the inequality also holds when \(\alpha+\beta>\pi\).

Since \(\theta(u_0,u_N)=\pi/2\), some pair \(u_{i-1},u_i\) has angular
distance \(\theta_i\ge \pi/(2N)\). For this pair,
\[
  \frac{L^2}{N^2}
  \ge \norm{y_i-y_{i-1}}^2
  =(\norm{y_i}-\norm{y_{i-1}})^2+
      4\norm{y_i}\norm{y_{i-1}}\sin^2(\theta_i/2)
  \ge 4a_N^2\sin^2\!\bigl(\pi/(4N)\bigr).
\]
The first conclusion follows. The continuous minimum is at most each
discrete minimum, and \(2N\sin(\pi/(4N))\to\pi/2\).
\end{proof}

\section{Invariant means and variance}

For the Hilbert-space argument, fix \(C\) and \(T\) as in
Theorem~\ref{thm:main}. Choose \(k<\pi/2\) with
\(\Lip(T^n)\le k\) for all \(n\ge1\).
Write \(\mathbb{N}_+=\{1,2,\ldots\}\).
Fix a positive normalized linear functional \(M\) on the bounded real
sequences indexed by \(\mathbb{N}_+\) that is invariant under the shift
\(a_n\mapsto a_{n+1}\). To obtain \(M\), take a weak-* cluster point of
the Ces\`aro averaging functionals in the dual unit ball.
For a bounded sequence \(a\), the Ces\`aro averages of \(a_n\) and
\(a_{n+1}\) differ by at most \(2\norm{a}_\infty/N\) at length \(N\),
so the cluster point is shift-invariant.

A mean on a set is a positive normalized linear functional on
the space of all bounded real functions on that set. A mean \(\mu\)
on \(C\) is \(T\)-invariant if \(\mu(f\circ T)=\mu(f)\) for every
such function \(f\).
For a fixed \(x_0\in C\), the prescription
\(\mu(f)=M_n f(T^n x_0)\) supplies one invariant mean.
The subscript on a mean denotes the variable on which it acts.

We use the Hilbert-space barycenter of a mean, as in the orbit-mean
construction in \cite[p.~92, Eq.~(2.1)]{wisnicki}. For any mean \(\mu\),
let \(b_\mu\) be the vector characterized by
\(\bil{b_\mu}{h}=\mu_x\bil{x}{h}\) for every \(h\in H\).
Boundedness of \(C\) makes the functional on the right continuous in
\(h\), so \(b_\mu\) exists by the Riesz representation theorem.
Positivity gives
\(\bil{b_\mu}{h}\le \sup_{x\in C}\bil{x}{h}\) for all \(h\in H\).
Closed convex separation then gives \(b_\mu\in C\).
Set \(r_\mu^2=\mu_x\norm{x-b_\mu}^2\). For \(a\in H\),
expanding the square around \(b_\mu\) yields
\begin{equation}\label{eq:variance}
  \mu_x\norm{x-a}^2=r_\mu^2+\norm{b_\mu-a}^2.
\end{equation}
If \(\mu\) is \(T\)-invariant, applying \eqref{eq:variance} with
\(a=Tb_\mu\) gives
\begin{equation}\label{eq:displacement}
  r_\mu^2+\norm{Tb_\mu-b_\mu}^2
    =\mu_x\norm{Tx-Tb_\mu}^2\le k^2 r_\mu^2.
\end{equation}

\begin{lemma}\label{lem:descent}
For each \(T\)-invariant mean \(\mu\) there exists a \(T\)-invariant
mean \(\nu\) such that
\begin{equation}\label{eq:descent}
  r_\nu^2+\norm{b_\nu-b_\mu}^2
      \le \left(\frac{2k}{\pi}\right)^2 r_\mu^2.
\end{equation}
\end{lemma}

\begin{proof}
Put \(b=b_\mu\) and \(r=r_\mu\).
On bounded \(H\)-valued functions on \(\mathbb{N}_+\times C\),
define the positive semidefinite bilinear form
\[
  (U,V)_*=M_n\bigl(\mu_x\bil{U(n,x)}{V(n,x)}\bigr).
\]
Cauchy--Schwarz for this form lets us quotient by the zero-seminorm
vectors and then complete to obtain a real Hilbert space \(K\).
In all expressions involving both means, \(\mu\) acts first.

For \(t\in[0,1]\) define \(h_t(x)=(1-t)b+tx\in C\), and let
\(\Gamma(t)\in K\) be the class of
\((n,x)\mapsto T^n(h_t(x))-b\).
For \(s,t\in[0,1]\), the Lipschitz bound on \(T^n\) gives
\[
  \norm{\Gamma(s)-\Gamma(t)}_K^2
  \le k^2 |s-t|^2\,\mu_x\norm{x-b}^2
  =k^2 r^2 |s-t|^2 .
\]
For each fixed \(n\), invariance of \(\mu\) under \(T^n\) gives
\[
  \mu_x\bil{T^n b-b}{T^n x-b}
  =\mu_x\bil{T^n b-b}{x-b}=0.
\]
Thus \((\Gamma(0),\Gamma(1))_*=0\). By Lemma~\ref{lem:angle}, there is
a single \(t\in[0,1]\) such that \(\norm{\Gamma(t)}_K\le 2kr/\pi\).

For this \(t\), define \(\nu\) by
\[
  \nu(f)=M_n\bigl(\mu_x f(T^n(h_t(x)))\bigr)
\]
for every bounded real function \(f\) on \(C\). This functional is
positive and normalized. Replacing \(f\) by \(f\circ T\) shifts the
outer index \(n\) by one, so \(\nu\) is \(T\)-invariant. By
\eqref{eq:variance} applied to \(\nu\) and the choice of \(t\),
\[
  r_\nu^2+\norm{b_\nu-b}^2
  =\nu_y\norm{y-b}^2
  =\norm{\Gamma(t)}_K^2
  \le (2k/\pi)^2r^2.
\]
\end{proof}

\section{The Hilbert-space theorem and sharpness}\label{sec:hilbert}

\begin{proof}[Proof of Theorem~\ref{thm:main}, existence]
Start with an invariant mean \(\mu_0\), and apply
Lemma~\ref{lem:descent} successively to construct \(\mu_j\) for \(j\ge1\).
Set \(b_j=b_{\mu_j}\), \(r_j=r_{\mu_j}\), and \(q=2k/\pi<1\).
Then \(r_j\le q^j r_0\) and
\(\norm{b_{j+1}-b_j}\le q^{j+1}r_0\).
The latter bound is summable, so \(b_j\) converges in norm to some \(p\in C\).
By \eqref{eq:displacement}, \(\norm{Tb_j-b_j}\le kr_j\to 0\).
Continuity of \(T\) yields \(Tp=p\).
\end{proof}

\begin{proof}[Proof of Theorem~\ref{thm:main}, sharpness]
Let \(B\) be the closed unit ball of real \(\ell_2\), let \(S\) be
the right shift, and put \(a=\pi/2\).
Baillon's formula \cite[\S2]{baillon}, which also defines a map on all
of \(B\), is
\[
  F(0)=e_1,\qquad
  F(ru)=\cos(ar)e_1+\sin(ar)Su
  \quad(0<r\le 1,\ \norm{u}=1).
\]
The two summands are orthogonal, so \(\norm{F(x)}=1\).
For unit \(x\), \(F(x)=Sx\). The right shift has no nonzero fixed vector,
so \(F\) has no fixed point. Also \(F^n=S^{n-1}F\) for every \(n\ge1\).
For unit \(u,v\) and \(0\le r,s\le1\),
\begin{align*}
  \norm{F(ru)-F(sv)}^2
    &=4\sin^2\!\bigl(a(r-s)/2\bigr)
        +\sin(ar)\sin(as)\norm{u-v}^2\\
    &\le a^2\bigl((r-s)^2+rs\norm{u-v}^2\bigr)
      =a^2\norm{ru-sv}^2.
\end{align*}
The ratio \(\norm{F(ru)-F(0)}/r=2\sin(ar/2)/r\)
tends to \(a\) as \(r\downarrow 0\). Since \(S\) is isometric,
\(\Lip(F^n)=a\) for every \(n\ge1\).
\end{proof}

Ferrer and Llorens-Fuster showed that the uniform Lipschitz constant
is at least \(\pi/2\) under every equivalent renorming of \(\ell_2\) for
a class of fixed-point-free mappings that includes Baillon's map
\cite{ferrer}. We use the original Hilbert norm in the sharpness argument.

For this example the invariant mean along the standard basis vectors
has barycenter \(0\) and variance \(1\).
For \(n,j\ge1\), \(F^n(te_j)=\cos(at)e_n+\sin(at)e_{n+j}\).
The two coordinate functions \((n,e_j)\mapsto e_n\) and
\((n,e_j)\mapsto e_{n+j}\) represent orthonormal vectors after extension by zero away from
the set of basis vectors. In the space used in Lemma~\ref{lem:descent}, the corresponding curve is a unit
quarter-circle, attaining equality in the estimate \(2L/\pi\) of
Lemma~\ref{lem:angle}.

\section{Fixed points and orbit error bounds in CAT(0) spaces}\label{sec:cat}

Dhompongsa, Kirk and Sims extended the \(k<\sqrt{2}\) fixed-point
theorem to bounded complete CAT(0) spaces \cite[Theorem~6]{dks}.
The next result gives the threshold \(\pi/2\) for a single map and
for semigroup actions with a left invariant mean.

Let \(C\) be a nonempty bounded complete CAT(0) space, and let
\((T_s)_{s\in S}\) be an action of a semigroup \(S\) on \(C\), so that
\(T_sT_t=T_{st}\). Assume \(M\) is a left invariant mean on
\(\ell^\infty(S)\), meaning \(M_t f(st)=M_t f(t)\) for all \(s\)
and all bounded \(f\). Assume \(\Lip(T_s)\le k\) for all \(s\) with
\(1\le k<\pi/2\). One may use \(k=1\) when the given bound is smaller.
Put \(q=2k/\pi\), let
\(F=\bigcap_{s\in S}\Fix T_s\), and write \([y,z]_t\) for the
point at parameter \(t\) on the constant-speed geodesic from \(y\) to \(z\).

\begin{theorem}\label{thm:cat-fixed}
Under these assumptions, \(F\) is nonempty and for every \(x\in C\),
\begin{equation}\label{eq:orbit-error}
 \dist(x,F)\le
 \frac{\bigl(M_s d(T_s x,x)^2\bigr)^{1/2}}{\sqrt{1-(2k/\pi)^2}}.
\end{equation}
The threshold \(\pi/2\) is sharp for this class of actions,
including actions given by the positive powers of one map.
\end{theorem}

For a single self-map \(T:C\to C\), take \(S=\mathbb N_+\) and
\(T_n=T^n\). In this case the hypothesis is
\(\sup_{n\ge1}\Lip(T^n)<\pi/2\), and \(F=\Fix T\).

A mean \(\mu\) on \(C\) is invariant for the action if
\(\mu(f\circ T_s)=\mu(f)\) for all \(s\). One such mean is
\(\mu(f)=M_s f(T_s x_0)\).
The CAT(0) squared distance midpoint inequality implies that
every minimizing sequence for \(E_\mu(y)=\mu_x d(x,y)^2\) is
Cauchy. Completeness and continuity give a minimizer \(b_\mu\), and
the midpoint inequality gives its uniqueness. Put \(r_\mu^2=E_\mu(b_\mu)\).
The CAT(0) squared distance inequality
along \([b_\mu,y]_t\), followed by \(t\downarrow0\), gives
\begin{equation}\label{eq:var}
 E_\mu(y)\ge r_\mu^2+d(b_\mu,y)^2 .
\end{equation}

\begin{lemma}\label{lem:bary}
Suppose \(\lambda\) is a mean on \(C\times C\) whose marginals are
\(\mu,\nu\), and \(D=(\lambda_{x,y}d(x,y)^2)^{1/2}\). Then
\[
 d(b_\mu,b_\nu)\le D,\qquad |r_\mu-r_\nu|\le D .
\]
The same estimates hold for two \(C\)-valued functions of one mean,
with \(D\) their mean-square distance and with the corresponding
pushforward means.
\end{lemma}

\begin{proof}
For a mean \(\lambda\) on any set, give \(C\)-valued functions the
pseudodistance \((\lambda d(U,V)^2)^{1/2}\). The triangle inequality
is Minkowski's inequality for the mean. Pointwise geodesics descend
to the zero-distance quotient by convexity of the CAT(0) metric.
They have their original constant-speed formula in the averaged
distance. Applying the squared distance midpoint inequality before
averaging gives the CAT(0) criterion \cite[II.1.9]{bh}. In the
completion, geodesic interpolation extends by the convexity of the
metric, and the midpoint inequality passes to the limit. The
constant functions form an isometric closed convex copy of \(C\).
The barycenters in the statement are the projections of the two
coordinate functions onto this copy. Projection is nonexpansive
\cite[II.2.4]{bh},
and distance to a set is \(1\)-Lipschitz.
\end{proof}

For an invariant \(\mu\), form the averaged CAT(0) space of
\(C\)-valued functions on \(S\times C\) as in Lemma~\ref{lem:bary},
using the mean \(M_s\mu_x\) and writing \(D\) for its metric.
Let \(B(s,x)=b_\mu\) and
\(\Gamma_\mu(t)(s,x)=T_s([b_\mu,x]_t)\).
Put \(A_\mu(t)=D(\Gamma_\mu(t),B)\). Then
\begin{equation}\label{eq:curve}
  A_\mu(1)=r_\mu,\qquad
  \Lip(\Gamma_\mu)\le k r_\mu,\qquad
  \min_t A_\mu(t)\le q r_\mu .
\end{equation}
The first equality follows by invariance. The Lipschitz bound
follows from constant speed of \([b_\mu,x]_t\).
For the last bound, \(B\) is the metric projection of
\(\Gamma_\mu(1)\) onto the closure of the convex set of functions
depending only on \(s\). In fact \eqref{eq:var} and invariance give,
for every such \(U\),
\[
 D(\Gamma_\mu(1),U)^2
   = M_s \mu_x d(x,U(s))^2
   \ge r_\mu^2+D(B,U)^2 .
\]
Since \(\Gamma_\mu(0)\) belongs to that set, the Alexandrov angle
at \(B\) between the two endpoints is at least \(\pi/2\) when both
endpoints differ from \(B\) \cite[II.2.4]{bh}.
If \(a=\min_t A_\mu(t)>0\), subdivide the curve into \(N\) equal
time intervals. By the triangle inequality for angles at \(B\), one pair of
successive subdivision points subtends an angle at least
\(\pi/(2N)\) at \(B\). The comparison angle is at least as large.
Both distances from \(B\) are at least \(a\), so the Euclidean
comparison law of cosines bounds the distance of this pair below by
\(2a\sin(\pi/(4N))\). Its upper bound is \(k r_\mu/N\).
Letting \(N\to\infty\) proves \eqref{eq:curve}. The case \(a=0\)
already has the required bound.

For a minimizing \(t\), the new mean
\[
  \mu'(f)=M_s\mu_x f(T_s([b_\mu,x]_t))
\]
is invariant by left invariance of \(M\). Equations \eqref{eq:var}
and \eqref{eq:curve} give
\begin{equation}\label{eq:cat-descent}
 r_{\mu'}^2+d(b_{\mu'},b_\mu)^2\le q^2 r_\mu^2.
\end{equation}

Also, for every invariant \(\mu\) and every \(s\in S\), invariance
and \eqref{eq:var} give
\begin{equation}\label{eq:disp}
  r_\mu^2+d(T_s b_\mu,b_\mu)^2
  \le \mu_x d(T_s x,T_s b_\mu)^2
  \le k^2r_\mu^2 .
\end{equation}

\begin{proof}[Proof of Theorem~\ref{thm:cat-fixed}]
Given \(x\in C\), start with \(\mu_0(f)=M_s f(T_s x)\) and
iterate \eqref{eq:cat-descent} to produce invariant means \(\mu_j\).
Set \(b_j=b_{\mu_j}\) and \(r_j=r_{\mu_j}\). Then \(r_j\le q^j r_0\)
and \(d(b_{j+1},b_j)\le q^{j+1}r_0\). Thus \(b_j\) converges to
some \(p\in C\). By \eqref{eq:disp}, \(d(T_s b_j,b_j)\to0\)
for every \(s\), so continuity gives \(p\in F\).

For the error estimate, observe that for \(0\le v\le q\),
\[
  \sqrt{q^2-v^2}\le \frac{q}{\sqrt{1-q^2}}(1-v),
\]
since the difference of the squared right and left sides is
\((v-q^2)^2/(1-q^2)\). Applied with \(v=r_{j+1}/r_j\),
\eqref{eq:cat-descent} gives
\[
  d(b_{j+1},b_j)\le \frac{q}{\sqrt{1-q^2}}(r_j-r_{j+1}).
\]
The bound also holds if \(r_j=0\), in which case both sides vanish.
Summing yields a common fixed point \(p\) with
\(d(b_0,p)\le qr_0/\sqrt{1-q^2}\). By Cauchy--Schwarz and
\eqref{eq:var},
\[
  d(x,p)\le d(x,b_0)+\frac{q}{\sqrt{1-q^2}}r_0
  \le \frac{\bigl(d(x,b_0)^2+r_0^2\bigr)^{1/2}}{\sqrt{1-q^2}}
  \le \frac{\bigl(M_s d(T_s x,x)^2\bigr)^{1/2}}{\sqrt{1-q^2}}.
\]
This proves \eqref{eq:orbit-error}. Baillon's map from
Section~\ref{sec:hilbert} acts by its positive powers on a bounded
complete CAT(0) space. The shift-invariant mean on \(\mathbb N_+\)
then gives the required mean for sharpness.
\end{proof}

\section{H\"older retractions at the sharp threshold}

\begin{theorem}\label{thm:holder}
Under the hypotheses of Theorem~\ref{thm:cat-fixed}, there is
a retraction \(R:C\to F\) and there are constants \(0<\theta\le1\)
and \(A<\infty\), depending only on \(k\), such that
\[
  d(Rx,Ry)\le A\,\diam(C)^{1-\theta} d(x,y)^\theta
  \quad(x,y\in C).
\]
If \(M\) is also right invariant, then \(RT_s=R\) for every \(s\).
In particular, for the positive powers of a single map \(T\), one
can take \(RT=R\).
\end{theorem}

Wi\'snicki obtained H\"older retractions in Hilbert spaces under a
\(\sqrt{2}\) bound and a mean on a suitable subspace of
\(\ell^\infty(S)\) \cite[Theorem~2.2]{wisnicki}. Esp\'inola Garc\'ia
and Huczek study the structure of fixed-point sets for amenable and
left reversible actions in CAT(0) spaces \cite{espinhuczek}.
The argument here uses the given left invariant mean on all of
\(\ell^\infty(S)\) and the angular estimate \eqref{eq:curve}.

\begin{proof}
Fix \(q<a<\rho<1\), and use the notation of \eqref{eq:curve}.
We define an update of the invariant mean, with \(M\) fixed.
For \(r_\mu>0\) set \(F_\mu(t)=A_\mu(t)/r_\mu\),
\(w_\mu(t)=(a-F_\mu(t))_+\) and \(Z_\mu=\int_0^1 w_\mu(t)\,dt\).
By \eqref{eq:curve}, \(F_\mu\) is \(k\)-Lipschitz, bounded by \(1+k\),
and has minimum at most \(q\). On an interval of length at least
\((a-q)/(2k)\), it is at most \((a+q)/2\). Thus
\(Z_\mu\ge\eta=(a-q)^2/(4k)>0\).
Choose \(0<\varepsilon<1\) such that
\(a^2+\varepsilon(1+k)^2<\rho^2\), and put
\[
  p_\mu(t)=\varepsilon+(1-\varepsilon)w_\mu(t)/Z_\mu .
\]
This is a continuous probability density on \([0,1]\) with
\(p_\mu\ge\varepsilon\) and
\(\int_0^1 A_\mu(t)^2 p_\mu(t)\,dt\le \rho^2r_\mu^2\).
If \(r_\mu=0\), take \(p_\mu=1\). In that case \eqref{eq:curve}
gives \(A_\mu\equiv0\), so the same energy bound holds.

Let \(Q_\mu\) be the inverse of the cumulative distribution
\(G_\mu(t)=\int_0^t p_\mu(s)\,ds\).
Fix a mean \(J\) on the bounded functions on \([0,1]\) extending
integration of continuous functions against the uniform law.
It exists by a norm-one Hahn--Banach extension, which is positive
because it sends \(1\) to \(1\).
For bounded \(f\) put
\[
  \mu'(f)=J_u M_s\mu_x f(T_s([b_\mu,x]_{Q_\mu(u)})).
\]
Invariance follows by shifting \(s\) on the left. For the squared
distance to \(b_\mu\), the function of \(u\) after the two inner
means is \(A_\mu(Q_\mu(u))^2\), which is continuous. Therefore
\[
  r_{\mu'}^2+d(b_{\mu'},b_\mu)^2
  \le\int_0^1 A_\mu(t)^2p_\mu(t)\,dt\le\rho^2r_\mu^2 .
\]

We verify stability for two initial means \(\mu,\nu\) coupled by a
mean \(\lambda\) on \(C\times C\). Write \(D=(\lambda d(x,y)^2)^{1/2}\)
and \(r_*=\max(r_\mu,r_\nu)\).
Busemann convexity of the CAT(0) metric and Lemma~\ref{lem:bary} give
\[
 \bigl(\lambda_{x,y}d([b_\mu,x]_t,[b_\nu,y]_t)^2\bigr)^{1/2}
 \le (1-t)d(b_\mu,b_\nu)+tD\le D .
\]
Using \(M_s\lambda_{x,y}\) and the triangle inequality now gives
\(\norm{A_\mu-A_\nu}_\infty\le (k+1)D\).
When both radii are positive, divide by the larger radius and
use \(|r_\mu-r_\nu|\le D\) and \(A_\mu/r_\mu,A_\nu/r_\nu\le k+1\).
This yields \(\norm{F_\mu-F_\nu}_\infty\le 2(k+1)D/r_*\).
Normalizing \(w_\mu,w_\nu\) changes their \(L^1\) distance by a factor
at most \(2/\eta\), since \(Z_\mu,Z_\nu\ge\eta\). Taking cumulative
distributions and their inverses gives
\[
 r_*\norm{Q_\mu-Q_\nu}_\infty\le K D,\qquad
 K=\max\{1,4(k+1)/(\eta\varepsilon)\}.
\]
Indeed, the cumulative distribution difference in sup norm is at most
the density difference in \(L^1\), and density at least
\(\varepsilon\) makes inversion stable with factor \(1/\varepsilon\).
If one radius vanishes, \(r_*\le D\) by Lemma~\ref{lem:bary}, so the
inequality still holds because both inverses take values in \([0,1]\).

Couple the updated means using the same \(s,u\) in the above formula,
with \(\lambda\) for the inner mean over \((x,y)\). This is a coupling
because \(\lambda\) has the stated marginals. The two interpolants
before \(T_s\) have mean-square distance at most
\[
 D+r_*\norm{Q_\mu-Q_\nu}_\infty\le(1+K)D .
\]
This follows by first using the same interpolation time and then
moving one interpolant along its geodesic. Consequently the new
coupling has distance at most \(LD\), where
\(L=\max\{1,k(1+K)\}\).

Starting from \(\mu_0^x(f)=M_s f(T_s x)\), iterate the update. For
two starting points \(x,y\), the synchronous initial coupling has
distance at most \(k d(x,y)\). Thus
\[
 d(b_{\mu_j^x},b_{\mu_j^y})\le k L^j d(x,y).
\]
The tail of each barycenter sequence is bounded by
\(\diam(C)\rho^{j+1}/(1-\rho)\). Its limit is common fixed by
\eqref{eq:disp}, which defines \(R\). An orbit
starting at a common fixed point stays there under the update, so
\(R|_F\) is the identity. Balancing the two tail bounds with
\(kL^j d(x,y)\) gives the H\"older exponent
\[
 \theta=\frac{\log(1/\rho)}{\log(L/\rho)}.
\]
For \(0<d(x,y)\le \diam(C)\), one may use
\[
 j=\left\lfloor\frac{\log(\diam(C)/d(x,y))}{\log(L/\rho)}\right\rfloor.
\]
With this choice, \(L^j d(x,y)\) and
\(\diam(C)\rho^{j+1}\) are both bounded by
\(\diam(C)^{1-\theta}d(x,y)^\theta\). Thus \(A=k+2/(1-\rho)\) suffices.
The singleton case is immediate.

If \(M\) is right invariant, then \(\mu_0^{T_s x}=\mu_0^x\), since
\(T_tT_s=T_{ts}\). The update is determined by its input mean, so
\(RT_s=R\). The shift-invariant mean on \(\mathbb N_+\) is both left
and right invariant.
\end{proof}

In particular, \(F\) is contractible. Fix \(p\in F\) and use the
homotopy \((x,t)\mapsto R([x,p]_t)\) on \(F\).

\section{Mean nonexpansiveness with arbitrary finite weights}

For \(m\ge1\), the mean nonexpansive condition introduced by
Goebel and Jap\'on Pineda \cite{gjp,gs} is
\begin{equation}\label{eq:alpha}
  \sum_{i=1}^{m}\alpha_i d(T^i x,T^i y)\le d(x,y)
  \quad(x,y\in C),
  \qquad
  \alpha_i\ge0,\quad \sum_{i=1}^m\alpha_i=1,\quad \alpha_1>0.
\end{equation}
Goebel's Problems~14 and~15 ask about fixed points beyond conditions
requiring large first weights \cite{goebelproblems}. P\'erez Garc\'ia and
Piasecki prove existence under a bound on a weighted moment in
terms of the Lifshitz characteristic \cite[Theorem~3.4]{pgp}.
Gallagher discusses the small-first-weight case in \cite[p.~15]{gallagher}.
The next theorem covers all the weights in \eqref{eq:alpha} in the
two specified geometric settings.

\begin{theorem}\label{thm:mean}
Let \(C\) be a nonempty bounded closed convex subset of a uniformly
convex Banach space or a complete CAT(0) space. Every self-map of \(C\)
satisfying \eqref{eq:alpha} has a fixed point. In the CAT(0) case, the
barycenters of the orbits with respect to any shift-invariant mean
define a nonexpansive retraction \(R:C\to\Fix T\) with \(RT=R\).
\end{theorem}

For \(p\ge1\), the same conclusions hold when the weighted inequality
is imposed on the \(p\)-th powers of the distances. Indeed, Jensen's
inequality for the finite weighted sum implies \eqref{eq:alpha}.

The scalar \(L^2\)
seminorm of a mean \(\mu\) is
\(\norm{f}_{2,\mu}=(\mu(f^2))^{1/2}\). Its quotient and completion
form a Hilbert space, by Cauchy--Schwarz for positive functionals.

\begin{lemma}\label{lem:seq}
Let \(\mu\) be a mean and \((u_n)_{n\ge0}\) a uniformly bounded
sequence of nonnegative functions on its domain. If
\(u_n\ge\sum_{i=1}^m\alpha_i u_{n+i}\) pointwise, with the weights
of \eqref{eq:alpha}, then \(u_n\) converges in \(L^2(\mu)\) to a
vector \(u_\infty\) with \(\norm{u_\infty}_{2,\mu}\le\norm{u_0}_{2,\mu}\).
\end{lemma}

\begin{proof}
Set \(c_j=\sum_{i=j+1}^m\alpha_i\) for \(0\le j<m\) and
\(v_n=\sum_{j=0}^{m-1}c_j u_{n+j}\). Then
\[
  v_n-v_{n+1}=u_n-\sum_{i=1}^m\alpha_i u_{n+i}\ge0 .
\]
The sequence \(v_n\) is bounded, nonnegative and nonincreasing
pointwise. For \(l\ge n\),
\(\norm{v_n-v_l}_{2,\mu}^2\le B\mu(v_n-v_l)\), where
\(B\) is a uniform bound on \(v_n\). Because \(\mu(v_n)\) is
nonincreasing and bounded, \(v_n\) converges in \(L^2(\mu)\).

Let \(P(z)=\sum_{j=0}^{m-1}c_jz^j\). The identity
\((1-z)P(z)=1-\sum_i\alpha_i z^i\) shows that \(P\) has no zeros
on the closed unit disk. Indeed, the right side can vanish there
only at \(z=1\): equality in the triangle inequality on the unit
circle, together with \(\alpha_1>0\), forces \(z=1\).
Also \(P(1)=\sum_i i\alpha_i>0\).
The Taylor coefficients \((\beta_j)_{j\ge0}\) of \(1/P\) are therefore
absolutely summable, by analyticity on a disk of radius greater than
one. The convolution identity gives
\(u_n=\sum_{j\ge0}\beta_j v_{n+j}\), with uniform absolute convergence.
The convergence of \(v_n\) in \(L^2(\mu)\) implies that of \(u_n\).

Write \((Au)_n=\sum_i\alpha_i u_{n+i}\). Positivity of \(A\) and
\(Au\le u\) give \(0\le (A^\ell u)_0\le u_0\) for every \(\ell\).
Each \((A^\ell u)_0\) is a convex combination of \(u_n\) with
\(n\ge\ell\). Its \(L^2(\mu)\) limit is \(u_\infty\), so
\(\norm{u_\infty}_{2,\mu}\le\norm{u_0}_{2,\mu}\).
\end{proof}

\begin{proof}[Proof of Theorem~\ref{thm:mean}]
Take a shift-invariant mean \(M\) on the positive integers, for
example a weak-* cluster point of the finite Ces\`aro averages.
For \(x_0\in C\), the functional \(\mu(f)=M_n f(T^n x_0)\)
satisfies \(\mu(f\circ T)=\mu(f)\). Let \(b\) minimize
\(E(y)=\mu_x d(x,y)^2\) on \(C\).
In either setting \(E\) has a unique minimizer and every minimizing
sequence converges to it. For CAT(0), this was shown in
Section~\ref{sec:cat} using the squared distance midpoint inequality. For a uniformly convex Banach
space, the squared norm has a positive midpoint gap on any bounded
ball whenever the two vectors have distance at least a given positive
number. To see this, a sequence of pairs with gap tending to zero
would first have the difference of the two norms tending to zero,
by the scalar inequality
\((a^2+b^2)/2-((a+b)/2)^2=(a-b)^2/4\). The larger norm
is bounded above by the ball radius and below by half the separation
of the two vectors. After dividing both vectors by the larger norm,
their norms tend to \(1\), their separation stays bounded below, and
their midpoint norm tends to \(1\). This contradicts uniform
convexity on the unit ball. Applying the positive midpoint gap to
\(x-y,x-z\) and taking \(\mu\) proves the minimizing-sequence claim.
Continuity of \(E\) gives existence and the midpoint gap gives uniqueness.

Apply Lemma~\ref{lem:seq} to \(u_n(x)=d(T^n x,T^n b)\).
Evaluating \eqref{eq:alpha} at \((T^n x,T^n b)\) gives its recurrence.
Invariance of \(\mu\) gives
\[
   E(T^n b)=\mu_x d(T^n x,T^n b)^2=\norm{u_n}_{2,\mu}^2.
\]
Since \(E(b)\) is the minimum, the right side converges to \(E(b)\)
and hence \(T^n b\to b\).
Since \(\Lip(T)\le1/\alpha_1\), this implies \(Tb=b\).

For the retraction in CAT(0), define \(R(x)\) as the minimizer of
\(M_n d(T^n x,y)^2\) in \(y\). The preceding argument shows it is
fixed, and shift invariance gives \(RT=R\). An orbit starting at a
fixed point is constant, so \(R\) fixes \(\Fix T\) pointwise. The
barycenter estimate in Lemma~\ref{lem:bary} gives
\[
  d(Rx,Ry)^2\le M_n d(T^n x,T^n y)^2\le d(x,y)^2 .
\]
For the last inequality, apply Lemma~\ref{lem:seq} on a one-point
domain to show that \(d(T^n x,T^n y)\) converges to a value at most
\(d(x,y)\). Positivity and shift invariance imply that \(M\) agrees
with ordinary limits.
\end{proof}

\section*{Use of generative AI}
OpenAI's ChatGPT was used to develop the mathematical arguments,
including the invariant-mean construction and the angular estimate,
and to draft and revise the manuscript.

\end{document}